\documentclass{scrartcl}
\usepackage{graphicx} 
\usepackage{xcolor}

\usepackage{enumerate}

\usepackage{amsmath, amsthm, amssymb}
\usepackage{mathtools}
\usepackage{hyperref}

\newtheorem{thm}{Theorem}[section]

\newtheorem{obs}[thm]{Observation}

\newtheorem{ques}[thm]{Question}

\newtheorem*{thm*}{Theorem}
\newtheorem*{lem*}{Lemma}
\newtheorem*{fact*}{Fact}
\newtheorem*{cor*}{Corollary}
\newtheorem*{conj*}{Conjecture}

\newtheorem{claim}{Claim}
\newtheorem*{claim*}{Claim}

\makeatletter
\newtheorem{claimwithin@}{Claim}

\makeatother

\theoremstyle{definition}

\newtheorem*{definition*}{Definition}
\newtheorem*{examp*}{Example}

\newcommand{\F}{\mathbb{F}}
\newcommand{\Fq}[1]{\F_q^{#1}}
\newcommand{\daisy}[3]{K^{#1}_{#2}(#3)}
\DeclareMathOperator{\ex}{ex}

\title{A Note on the Tur\'an Density of Daisies}
\author{Natalie Behague\footnote{School of Mathematical Sciences, Dublin City University, Dublin, Ireland. \texttt{natalie.behague@dcu.ie}}, \ Asier Calbet\footnote{Department of Mathematics and Mathematical Statistics, Ume\r{a} University, Ume\r{a}, Sweden. \texttt{asier.calbet@umu.se}}}
\date{December 2026}

\begin{document}

\maketitle
\begin{abstract}
The daisy $\daisy{s}{t}{r}$ is the $r$-graph with vertex set $S \cup T$, where $S$ and $T$ are disjoint sets of size $r-s$ and $t$ respectively, whose edges are all sets of size $r$ containing $S$. Its Tur\'an density is denoted by $\pi\big(\daisy{s}{t}{r}\big)$. A simple averaging argument shows that the limit $\lim_{r \to \infty} \pi\big(\daisy{s}{t}{r}\big)$ exists and Bollobás, Leader and Malvenuto conjectured in 2011 that it is always $0$. This was disproved in 2024 by Ellis, Ivan and Leader in a major breakthrough using a simple linear algebra construction. Using this construction, they showed that $\lim_{r \to \infty} \pi\big(\daisy{2}{t}{r}\big)=1-\Theta(1/t)$ for large $t$, and they asked whether $\lim_{r \to \infty} \pi\big(\daisy{3}{t}{r}\big)=1-\Theta(1/t^2)$. In this brief note, we use a variant of their linear algebra construction to answer this question in the affirmative. In fact, we show more generally that $\lim_{r \to \infty} \pi\big(\daisy{s}{t}{r}\big)=1-\Theta(1/t^{s-1})$ for every fixed $s \geq 2$.
\end{abstract}

\section{Introduction}
For an $r$-graph $H$ with at least one edge, we define the \emph{Tur\'{a}n number} for every integer $n \geq 0$ to be
\[\ex(n,H)  = \max\{e(G): G \text{ an $n$-vertex $r$-graph not containing $H$}\} \ .\]
A simple averaging argument (see Observation~\ref{obs:decrease_with_n}) shows that the density $\ex(n,H)/\binom{n}{r}$ decreases with $n$. Since this sequence is bounded below by $0$, it follows that it tends to a limit, which we call the \emph{Tur\'{a}n density}
\[\pi(H) = \lim_{n\to\infty} \frac{\ex(n,H)}{\binom{n}{r}} \ . \]

For $2$-graphs (i.e. ordinary graphs), the Tur\'{a}n density is $\pi(H)=(\chi(H)-2)/(\chi(H)-1)$, where $\chi(H)$ is the chromatic number of $H$, by the Erd\H{o}s-Stone-Simonovits Theorem~\cite{ErdosStone1946, ErdosSimonovits1966}. However, the Tur\'{a}n densities of hypergraphs (i.e. $r$-graphs with $r \geq 3$) are much less understood -- see surveys~\cite{survey_keevash,survey_sid} for what is known. Even the Tur\'{a}n density of the complete $s$-graph $K_t^{s}$ on $t$ vertices is not known for $t>s>2$. A general lower bound due to Sidorenko~\cite{sidorenko} and a general upper bound due to de Caen~\cite{deCaen} are as follows:
\begin{equation}\label{eq:deCaen}
  1 - \left(\frac{s-1}{t - 1}\right)^{s-1} \ \le \ \pi\left(K_t^{s}\right) \ \le \  1 - \frac{1}{\binom{t-1}{s-1}} \ .
\end{equation}

For an $s$-graph $H$ and an integer $r \geq s$, the \emph{$r$-augmentation} $H(r)$ is the $r$-graph obtained by adding a set $S$ of $r-s$ new vertices and replacing each edge $e$ of $H$ by $e \cup S$. The concept of $r$-augmentations is also known by a host of other names including \emph{$r$-suspensions}, \emph{$(r - s)$-fold enlargements} and \emph{cones}. 
A special case of hypergraph augmentations of particular interest are the $r$-augmentations of the complete graphs $K_t^s$, which are known as \emph{daisies} and denoted by $\mathcal{D}_r(s,t)$ in~\cite{daisies}. 

Tur\'{a}n numbers of $r$-augmentations are closely related to link graphs. Given an $r$-graph $G$ with vertex set $V$ and a subset $S \subseteq V$ of size $s$, the \emph{link graph} of $S$ is the $(r-s)$-graph with vertex set $V \setminus S$ and edge set $\{T \subseteq V \setminus S: S \cup T \in E(G) \}$. An $r$-graph $G$ is $H(r)$-free if and only if every link of a set of $r-s$ vertices is $H$-free. There are numerous results (see~\cite{pikhurko,cheng2026turan,daisies,sidorenko2024turan}, Section 5.2.5 in~\cite{gerbner2018extremal} and `extended tree' in~\cite{survey_keevash}) on the Tur\'{a}n densities of $r$-augmentations (as suggested by the myriad alternative names!).

Another simple averaging argument (see Observation~\ref{obs:decrease_with_r}) shows that for every $s$-graph $H$ with at least one edge, the Tur\'{a}n density $\pi(H(r))$ decreases with $r$. Since this sequence is bounded below by zero, it again follows that it tends to a limit. It is then natural to ask what $\lim_{r \to \infty} \pi(H(r))$ is. 

 Bollobás, Leader and Malvenuto~\cite{BLM_conj} conjectured that this limit is always $0$. By monotonicity ($\pi(H_1) \leq \pi(H_2)$ if $H_1 \subseteq H_2$), to prove this conjecture, it would be sufficient to prove it for daisies, i.e. in the special case when $H=K_t^s$ for some $t \geq s \geq 2$ (since every graph is a subgraph of a complete graph). However, this conjecture was disproved by Ellis, Ivan and Leader in  a major  breakthrough~\cite{daisies}.  Specifically, they proved that

\[ \lim_{r\to \infty} \pi\left(K_4^2(r)\right) \ \geq \ \prod_{k=1}^{\infty} \left(1-\frac{1}{2^k}\right) \ \approx \ 0.29 \ . \]

The disproof is via a simple linear algebra construction. The same construction and modifications thereof have been used for several different problems, including Tur\'{a}n problems in the hypercube~\cite{daisies}, erasure list-decodable codes~\cite{alon}, edge-sets
in hypercubes avoiding a 10-cycle~\cite{GM25}, maximising the number of bases in matroids~\cite{vdPWW25} and visibility
in hypercubes~\cite{AL26}.

Using their linear algebra construction,  Ellis, Ivan and Leader showed~\cite[Theorem 5]{daisies} that for large $t$,
\begin{equation}\label{eq:graph_daisies} \lim_{r\to \infty} \pi\left(K_t^2(r)\right) \  \geq \  1 - \frac{1}{t} + o\left(\frac{1}{t} \right) \ .\end{equation}
This is optimal up to the $o(1/t)$ error term, since 
\[ \lim_{r\to \infty} \pi\left(K_t^2(r)\right) \ \leq \ \pi\left(K_t^2\right) \ = \ \frac{t-2}{t-1} \ = \ 1 - \frac{1}{t} + o\left(\frac{1}{t} \right) \ , \]
because $\pi\left(K_t^2(r)\right)$ decreases with $r$. Therefore, in \eqref{eq:graph_daisies} we can replace the inequality by equality. 

For higher uniformities $s \geq 3$, the same argument but using \eqref{eq:deCaen} instead of Tur\'an's theorem gives that for fixed $s$ and large $t$,
\begin{equation}\label{eq:upper to match}
 \lim_{r\to \infty} \pi\left(K_t^s(r)\right) \ \leq \ \pi\left(K_t^s\right) \ = \ 1 - \Theta\left(\frac{1}{t^{s-1}}\right)  \ .
\end{equation}
Ellis, Ivan and Leader were interested in proving matching lower bounds, analogous to \eqref{eq:graph_daisies}, but were only able to show a result
\cite[Theorem 10]{daisies} implying that for fixed even $s \geq 2$ and large $t$, $\lim_{r\to \infty} \pi\left(\daisy{s}{t}{r}\right)  \ge  1 - O\left(1/t^{s/2}\right)$. Already for $s=3$, this leaves the following question open.
\begin{ques}[{Ellis, Ivan and Leader~\cite[Section 4, Concluding remarks]{daisies}}]\label{q:main}
Is it true that for large $t$,
    \[\lim_{r\to \infty} \pi\left(\daisy{3}{t}{r}\right) \ \geq \  1 - O\left(\frac{1}{t^{2}}\right) \ ?\]
\end{ques}

In this brief note we answer Question~\ref{q:main} in the affirmative. In fact, we prove a lower bound matching \eqref{eq:upper to match} for all uniformities $s$.
\begin{thm}\label{thm:main}
For fixed $s \geq 2$ and large $t$,
\[
\lim_{r\to \infty} \pi\left(\daisy{s}{t}{r}\right) \  \ge \  1 - \frac{(s-1)^{s-1}}{t^{s-1}} + o\left(\frac{1}{t^{s-1}}\right) \ . \]
\end{thm}

\noindent Combining Theorem~\ref{thm:main} with \eqref{eq:upper to match} gives
\[\lim_{r\to \infty} \pi\left(\daisy{s}{t}{r}\right) \ = \ 1 - \Theta\left(\frac{1}{t^{s-1}}\right)
\]
for fixed $s \geq 2$ and large $t$.

 The rest of the paper is organised as follows. We first make some observations in Section~\ref{sec:prelim} that we will use later. In Section~\ref{sec:construction}, we prove Theorem~\ref{thm:main} using a variant of the linear algebra construction in~\cite{daisies}. In fact, we prove a lower bound on $\lim_{r\to\infty}\pi\big(\daisy{s}{t}{r}\big)$ for general $s$ and $t$ (see Theorem~\ref{thm:main_more_precise}). Finally, we end with some open questions in Section~\ref{sec:final}.

\section{Preliminaries}\label{sec:prelim}

We start with two observations that are the result of standard averaging arguments.

\begin{obs}\label{obs:decrease_with_n}
    For every fixed $r$-graph $H$ with at least one edge, the sequence $\ex(n,H)/\binom{n}{r}$ is decreasing in $n$. 
\end{obs}
\begin{proof}
   Let $n \geq m \geq r$ be integers and $G$ be an $H$-free $r$-graph on $n$ vertices with $\ex(n,H)$ edges. Then every $m$-vertex induced subgraph $G' \subseteq  G$ is also $H$-free, so $e(G') \le \ex(m, H)  $. Each edge of $G$ is included in $\binom{n-r}{m-r}$ such $G'$, so summing over all $G'$, $\binom{n-r}{m-r} \ex(n,H) \leq \binom{n}{m} \ex(m, H)$, which is equivalent to $\ex(n,H)/\binom{n}{r} \leq \ex(m,H)/\binom{m}{r}$. 
\end{proof}

\begin{obs}\label{obs:decrease_with_r}
     For every fixed integer $n \geq 0$ and $s$-graph $H$ with at least one edge, the sequence $\ex(n+r,H(r))/\binom{n+r}{r}$ is decreasing in $r$.
\end{obs}
\begin{proof}
Let $r \geq t \geq s$ be integers and $G$ be an $H(r)$-free $r$-graph on $n+r$ vertices with $\ex(n+r,H(r))$ edges. Then every link graph $L$ of a set of $r-t$ vertices of $G$ is an $H(t)$-free $t$-graph on $n+t$ vertices, so $e(L) \leq \ex(n+t,H(t))$. Each edge of $G$ contributes an edge to $\binom{r}{r-t}$ such $L$, so summing over all $L$, $\binom{r}{r-t} \ex(n+r,H(r)) \leq  \binom{n+r}{r-t} \ex(n+t,H(t))$, which is equivalent to $\ex(n+r,H(r))/\binom{n+r}{r} \leq \ex(n+t,H(t))/\binom{n+t}{t}$ as required.
\end{proof}

\noindent Using Observation~\ref{obs:decrease_with_r}, it is easy to see that for every $s$-graph $H$ with at least one edge, the Tur\'an density $\pi(H(r))$ decreases with $r$.

Since $\pi(H(r))$ is a decreasing sequence, to prove a lower bound on $\lim_{r \to \infty} \pi(H(r))$, one needs to prove a lower bound on $\pi(H(r))$ for each large $r$. Since $\pi(H(r)) = \lim_{n \to \infty} \ex(n,H(r))/ \binom{n}{r}$ and $\ex(n,H(r))/ \binom{n}{r}$ is also a decreasing sequence, one needs to prove a lower bound on $\ex(n,H(r))/ \binom{n}{r}$ for each large $r$ and all large enough $n$ (where `large enough' can depend on $r$).

In~\cite{daisies}, this is done in two steps. First, the authors use a linear algebra construction to obtain, for each $r$, a lower bound on $\ex(n,H(r))/ \binom{n}{r}$ for a specific $n=n_r$, which is exponential in $r$. Then, for larger $n$, they blow up this construction. While taking blow-ups decreases the density, since $n_r$ is more than quadratic in $r$, this loss vanishes in the $r \to \infty$ limit, as shown in~\cite{daisies}.

The next observation allows us to avoid this blow-up step. As a consequence, the requirement $n_r=\Omega(r^2)$ can be significantly relaxed. While we do not need the full strength of Observation~\ref{lem:change_limits} to prove Theorem~\ref{thm:main}, we consider it worth noting.

\begin{obs} \label{lem:change_limits} Let $H$ be an $s$-graph with at least one edge and $(n_r)_{r \geq s}$ be a sequence of integers such that $n_r-r \to \infty$ as $r \to \infty$. Then
\[ \lim_{r\to\infty} \ \frac{\ex(n_r,H(r))}{\binom{n_r}{r}} \ = \   \lim_{r \to \infty}\pi\left(H(r)\right) \ . \] 
\end{obs}
\begin{proof}
Note first that for every integer $r \geq s$ with $n_r \geq r$, by Observation~\ref{obs:decrease_with_n} and the fact that $\pi\left(H(r)\right)$ is decreasing with $r$, 
\[ \frac{\ex(n_r,H(r))}{\binom{n_r}{r}} \ \geq \ \lim_{n \to \infty} \ \frac{\ex(n,H(r))}{\binom{n}{r}} \ = \ \pi\left(H(r)\right) \ \geq \ \lim_{r \to \infty}\pi\left(H(r)\right) \ . \]
Now let $\epsilon>0$. Pick an integer $t \geq s$ with $\pi\left(H(t)\right) \leq \lim_{r \to \infty}\pi\left(H(r)\right)+\epsilon$. Then, since $n_r-r \to \infty$ as $r \to \infty$,

\[ \lim_{r \to \infty} \ \frac{\ex(n_r-r+t,H(t))}{\binom{n_r-r+t}{t}} \ = \ \lim_{n \to \infty} \ \frac{\ex(n,H(t))}{\binom{n}{t}} \ = \ \pi\left(H(t)\right) \ \leq \ \lim_{r \to \infty}\pi\left(H(r)\right)+\epsilon \ ,  \]

\noindent so $\ex(n_r-r+t,H(t))/\binom{n_r-r+t}{t} \leq \lim_{r \to \infty}\pi\left(H(r)\right)+2\epsilon$ for large enough $r$. But then by Observation~\ref{obs:decrease_with_r},

\[ \frac{\ex(n_r,H(r))}{\binom{n_r}{r}} \ \leq \ \frac{\ex(n_r-r+t,H(t))}{\binom{n_r-r+t}{t}} \ \leq \ \lim_{r \to \infty}\pi\left(H(r)\right)+2\epsilon  \]

\noindent for large enough $r$. Since $\epsilon>0$ is arbitrary, the result follows.
\end{proof}

We now introduce the concept of hypergraph duals.
For an $s$-graph $H$ with $v$ vertices, define the \emph{dual} $H^*$ to be the $(v-s)$-graph on the same vertex set whose edges are the complements of the edges of $H$. We will use the following observation in Section~\ref{sec:construction}.  

\begin{obs}\label{eq:dual}
For every $s$-graph $H$ with at least one edge, $\lim_{r \to \infty} \pi(H(r)) = \lim_{r \to \infty} \pi(H^*(r)) $.    
\end{obs}

\begin{proof}
Let $v$ be the number of vertices in $H$. Note that for all integers $r \geq s$ and $n \geq r+v-s$, an $r$-graph $G$ on $n$ vertices contains $H(r)$ if and only if $G^*$ contains $H^*(n-r)$. In particular, $\ex(n,H(r))=\ex(n,H^*(n-r))$. Hence, applying Observation~\ref{lem:change_limits} with $n_r = 2r$, we obtain
\[ \lim_{r \to \infty} \pi(H(r)) \ = \ \lim_{r \to \infty} \frac{\ex(2r,H(r))}{\binom{2r}{r}} \ = \ \lim_{r \to \infty} \frac{\ex(2r,H^*(r))}{\binom{2r}{r}} \ = \ \lim_{r \to \infty} \pi(H^*(r)) \ . \] 
\end{proof}

The hypothesis $n_r-r \to \infty$ as $r \to \infty$ in Observation~\ref{lem:change_limits} is necessary. Indeed, for every $s$-graph $H$ with $v$ vertices and at least one edge, if $n_r = r+t$ for some fixed integer $t \geq v-s$, then
\[ \lim_{r\to\infty} \ \frac{\ex(n_r,H(r))}{\binom{n_r}{r}} \ = \ \lim_{r\to\infty} \ \frac{\ex(r+t,H(r))}{\binom{r+t}{r}} \ = \ \lim_{r\to\infty} \ \frac{\ex(r+t,H^*(t))}{\binom{r+t}{t}} \ = \ \pi(H^*(t)) \ .   \]

\noindent We have $\pi(H^*(t)) \geq \lim_{r \to \infty} \pi(H^*(r)) = \lim_{r \to \infty} \pi(H(r))$, and in general we should expect this inequality to be strict. For example, if $H=K_3^1$, then $\pi(H^*)=\pi(K_3^2)=1/2$, but $\lim_{r \to \infty} \pi(H(r))=\lim_{r \to \infty} \pi(K_3^1(r))=0$, since $\pi(K_3^1)=0$.

\section{Proof of Theorem~\ref{thm:main}}\label{sec:construction}

For general $s$ and $t$, the best lower bound on $\lim_{r\to \infty} \pi\left(\daisy{s}{t}{r}\right)$  that we can obtain using our argument is the following. 

\begin{thm}\label{thm:main_more_precise}
    Let $s$, $t$ and $m$ be integers and $q$ be a prime power such that one of the following holds.
    \begin{enumerate}[(i)]
        \item  $0 \leq m \leq s-2$ and $(q^{s-m-1}-1)t/(q^{s-m}-1)>s-1$. \label{case:s}
        \item  $0 \leq m \leq t-s-2$ and $(q^{t-s-m-1}-1)t/(q^{t-s-m}-1)>t-s-1$. \label{case:t-s}
    \end{enumerate}
    Then
        \[\lim_{r\to \infty} \pi\left(\daisy{s}{t}{r}\right) \ \ge \ \prod_{k=m+1}^{\infty} \left(1-\frac{1}{q^k}\right) \ . \]
            
\end{thm}

\noindent Before proving Theorem~\ref{thm:main_more_precise} we deduce Theorem~\ref{thm:main} from it. To do so, we only need case \eqref{case:s} with $m = s-2$. 

\begin{proof}[Proof of Theorem~\ref{thm:main}]
For fixed $s \geq 2$ and large $t$, let $m=s-2$ and $q$ be the largest prime power with $q<(t-s+1)/(s-1)$. Then the conditions of case \eqref{case:s} in Theorem~\ref{thm:main_more_precise} are satisfied, so 
\[ \lim_{r \to \infty} \pi(K_t^s(r)) \ \geq \ \prod_{k=s-1}^{\infty} \left(1-\frac{1}{q^k} \right) \ = \ 1-\frac{1}{q^{s-1}} + O\left(\frac{1}{q^s} \right) \ .  \]
By the prime number theorem~\cite{PNT}, $p_n=(1+o(1)) n \ln n$, where $p_n$ is the $n$-th prime, so $p_{n+1}/p_n \to 1$ as $n \to \infty$. Hence $q=(1+o(1)) t/(s-1)$, so
\[ \lim_{r \to \infty} \pi(K_t^s(r))  \ \geq \ 1-\frac{1}{q^{s-1}} + O\left(\frac{1}{q^s} \right) \ = \ 1 - \frac{(s-1)^{s-1}}{t^{s-1}} + o\left(\frac{1}{t^{s-1}} \right) \ ,  \]
as required.

\end{proof}

To prove Theorem~\ref{thm:main_more_precise} we construct $r$-graphs that do not contain large daisies and have high edge density. Let $m \geq 0$ be an integer, $q$ be a prime power and $\mathbb{F}_q$ be the unique field of order $q$. The linear algebra construction in~\cite[Proof of Theorem 10]{daisies} is the $r$-graph on vertex set $\mathbb{F}_q^{r+m}$ whose edges are all linearly independent sets of size $r$ when $\mathbb{F}_q^{r+m}$  is regarded as a vector space over $\mathbb{F}_q$. We instead use a dual construction, namely the $r$-graph on vertex set $\mathbb{F}_q^{r-m}$ whose edges are all \emph{spanning} sets of size $r$.

\begin{proof}[Proof of Theorem~\ref{thm:main_more_precise}]
By Observation~\ref{eq:dual},
$\lim_{r \to \infty} \pi\big(\daisy{s}{t}{r}\big) = \lim_{r \to \infty} \pi\big(\daisy{t-s}{t}{r}\big) $, so it suffices to prove case \eqref{case:s}.  

For each integer $r \ge s$, let $G_r$ be the $r$-graph on vertex set $\Fq{r-m}$ whose edges are all spanning sets of size $r$ when $\Fq{r-m}$ is regarded as a vector space over $\mathbb{F}_q$.

\begin{claim}
\label{claim:no_daisy}
$G_r$ does not contain $\daisy{s}{t}{r}$.
\end{claim}
\begin{proof}
Suppose for contradiction that $G_r$ does contain a copy of $\daisy{s}{t}{r}$. Then there are disjoint subsets $S, T \subseteq \Fq{r-m}$ with $|S|=r-s$ and $|T|=t$ such that $S \cup R$ spans $\Fq{r-m}$ for every subset $R \subseteq T$ with $|R|=s$. Since $|S|=r-s$, the subspace of $\Fq{r-m}$ spanned by $S$ has dimension at most $r-s$, so is contained in a subspace $W$ of $\Fq{r-m}$ of dimension exactly $r-s$. Then the quotient space $\Fq{r-m}/W$ has dimension $s-m$.

By symmetry, every non-zero element of $\Fq{r-m}/W$ is in the same proportion of subspaces of $\Fq{r-m}/W$ of codimension $1$, so by double counting, this proportion must equal the proportion of non-zero elements in a subspace of $\Fq{r-m}/W$ of codimension $1$, which is $(q^{s-m-1}-1)/(q^{s-m}-1)$. Hence, for each $v \in T$, the proportion of subspaces of $\Fq{r-m}/W$ of codimension $1$ containing $v+W$ is at least $(q^{s-m-1}-1)/(q^{s-m}-1)$. By averaging, it follows that for some subspace $U$ of $\Fq{r-m}/W$ of codimension $1$, the proportion of $v \in T$ with $v+W \in U$ is at least $(q^{s-m-1}-1)/(q^{s-m}-1)$.

By assumption, $(q^{s-m-1}-1)t/(q^{s-m}-1) > s-1$, so there is a subset $R \subseteq T$ with $|R|=s$ such that $v+W \in U$ for all $v \in R$. Then $S \cup R$ does not span $\Fq{r-m}$, a contradiction. 
\end{proof}

\begin{claim}\label{claim:edge_density} 
    \[\lim_{r\to \infty} \ \frac{e(G_r)}{\Bigl( \genfrac{}{}{0pt}{1}{q^{r-m}}{r} \Bigr)} \ = \ \prod_{k=m+1}^{\infty} \left(1-\frac{1}{q^k}\right) \ .\]
\end{claim}
\begin{proof}

Throughout the proof of Claim~\ref{claim:edge_density}, we think of $q$ and $m$ as fixed and $r$ as large. Counting spanning sets is not as straightforward as counting linearly independent sets, but we show that in the $r \to \infty$ limit, we can reduce the former to the latter using the duality between the rows and columns of a matrix. 

Instead of counting spanning sets of size $r$ in $\mathbb{F}_q^{r-m}$, let us first count spanning $r$-tuples $(v_1,\dots,v_r) \in (\mathbb{F}_q^{r-m})^r$. By forming a matrix with columns $v_1$ up to $v_r$, we see that the number of spanning $r$-tuples is equal to the number of matrices over $\mathbb{F}_q$ with $r$ columns and $r-m$ rows with column rank $r-m$. Since column rank is equal to row rank, this is equal to the number of matrices over $\mathbb{F}_q$ with $r$ columns and $r-m$ rows with row rank $r-m$. By considering the rows $w_1,\dots,w_{r-m}$ of such matrices, we see that this is equal to the number of linearly independent $(r-m)$-tuples $(w_1,\dots,w_{r-m}) \in (\mathbb{F}_q^r)^{r-m}$.

It is straightforward to count such linearly independent $(r-m)$-tuples. Indeed, if we choose the $w_i$ in order, linear independence is equivalent to each $w_i$ not being in the linear span of the previous $w_j$. There are $q^r-q^{i-1}$ choices for $w_i$ given $w_1,\ldots,w_{i-1}$, so the number of linearly independent $(r-m)$-tuples $(w_1,\dots,w_{r-m}) \in (\mathbb{F}_q^r)^{r-m}$ is 

\[ \prod_{i=1}^{r-m} \left(q^r-q^{i-1}\right) \ = \ q^{r(r-m)} \prod_{k=m+1}^r \left(1-\frac{1}{q^k}\right) \ = \ \left(1+o(1)\right) \left( \prod_{k=m+1}^{\infty} \left(1-\frac{1}{q^k}\right)  \right) q^{(r-m)r} \ . \]

Unlike linearly independent tuples, spanning tuples can have repeated entries. However, for any two indices $1 \leq i < j \leq r$, the number of $r$-tuples $(v_1,\dots,v_r) \in (\mathbb{F}_q^{r-m})^r$ with $v_i=v_j$ is $q^{(r-m)(r-1)}$, so by a union bound, the number of $r$-tuples $(v_1,\dots,v_r) \in (\mathbb{F}_q^{r-m})^r$ with a repeated entry is at most $\binom{r}{2} q^{(r-m)(r-1)} = o\left(q^{(r-m)r}\right)$. In particular, the number of spanning $r$-tuples $(v_1,\dots,v_r) \in (\mathbb{F}_q^{r-m})^r$ with a repeated entry is $o\left(q^{(r-m)r}\right)$.

Putting everything together, the number of spanning $r$-tuples $(v_1,\dots,v_r) \in (\mathbb{F}_q^{r-m})^r$ with no repeated entry is

\[ \left(1+o(1)\right) \ \left( \prod_{k=m+1}^{\infty} \left(1-\frac{1}{q^k}\right)  \right) \ q^{(r-m)r} \ , \]

\noindent so the number of spanning sets of size $r$ in $\mathbb{F}_q^{r-m}$ is 

\[ \frac{1+o(1)}{r!} \ \left( \prod_{k=m+1}^{\infty} \left(1-\frac{1}{q^k}\right)  \right) \ q^{(r-m)r} \ . \]
\noindent Since

\[ \Bigl( \genfrac{}{}{0pt}{1}{q^{r-m}}{r} \Bigr) \ = \ \frac{1+o(1)}{r!} \ q^{(r-m)r} \ , \]

\noindent the claim follows.

\end{proof}

Applying Observation~\ref{lem:change_limits} with $n_r=q^{r-m}$ and using Claims~\ref{claim:no_daisy} and~\ref{claim:edge_density}, we obtain

\[ \lim_{r \to \infty} \pi(K_t^s(r)) \ = \ \lim_{r \to \infty} \ \frac{\ex(q^{r-m},K_t^s(r))}{\Bigl( \genfrac{}{}{0pt}{1}{q^{r-m}}{r} \Bigr)} \ \geq \ \lim_{r\to \infty} \ \frac{e(G_r)}{\Bigl( \genfrac{}{}{0pt}{1}{q^{r-m}}{r} \Bigr)} \ = \ \prod_{k=m+1}^{\infty} \left(1-\frac{1}{q^k}\right) \ ,  \]
as required. 
\end{proof}

\section{Open Questions}\label{sec:final}

Having shown that $\lim_{r \to \infty} \pi(K_t^s(r))=1-\Theta(1/t^{s-1})$ for fixed $s \ge 2$ and large $t$, the natural next question is the following.
\begin{ques}
    Let $s \geq 2$ be fixed and $t$ be large. What is the correct constant $c(s)$ (if it exists) such that 
    \[\lim_{r\to\infty} \pi\left(\daisy{s}{t}{r}\right) \ = \ 1 - \frac{c(s)}{t^{s-1}} + o\left(\frac{1}{t^{s-1}}\right) \ ? \]
\end{ques}
\noindent We know that $c(2)=1$ by (\ref{eq:graph_daisies}). For general $s \geq 2$, by de Caen's upper bound \eqref{eq:deCaen} and Theorem~\ref{thm:main}, we have
\[ (s-1)! \ \le \ c(s) \ \le \ (s-1)^{s-1} \ .\]
By  Stirling's formula, the ratio between these two bounds is exponential in $s$.

For fixed $s \geq 2$ and large $t$,
Sidorenko's lower bound \eqref{eq:deCaen} gives 

\begin{equation}\label{asymp Sid}
\pi\left(K_t^s\right) \  \ge \  1 - \frac{(s-1)^{s-1}}{t^{s-1}} + o\left(\frac{1}{t^{s-1}}\right) \ .    
\end{equation}

\noindent So Theorem~\ref{thm:main} is the best result we could hope for, in the sense that any improvement on the constant $(s-1)^{s-1}$ in Theorem~\ref{thm:main} would give an improvement on the constant $(s-1)^{s-1}$ in \eqref{asymp Sid}. In particular, if the inequality in \eqref{asymp Sid} is in fact an equality, then $c(s)=(s-1)^{s-1}$.

It is known that Sidorenko's lower bound on $\pi\left(K_t^{s}\right)$ is not always tight. For example, in the recent paper~\cite{GPKW}, Gao, Kuang, Pikhurko and Wang showed that $\pi\left(K_{s+1}^{s}\right) \ge 1 - 4/(s+2)$ for all $s$. By Observation~\ref{eq:dual}, $\lim_{r \to \infty} \pi\left(\daisy{s}{s+1}{r}\right) = \lim_{r \to \infty} \pi\left(K_{s+1}^1(r)\right) = 0$ for all $s$ (since the Tur\'an density of every $1$-graph is $0$). So  when $t = s+1$, there is a significant gap between $\pi\left(K_{t}^{s}\right)$ and $\lim_{r\to\infty} \pi\left(\daisy{s}{t}{r}\right)$.

\bigskip

It is also natural to consider
$\lim_{r \to \infty} \pi(H(r))$ for general $s$-graphs $H$, rather than only complete graphs. Determining this limit may be very difficult in general, as determining hypergraph Tur\'an densities has proved to be difficult (although it could be the case that the problem somehow becomes easier in the limit). A potentially more tractable but still interesting question is the following, previously asked by the second author of this paper and directly inspired by~\cite{daisies}.
\begin{ques}[{\cite[Problem 30.5]{bcc}}]\label{q:pi=0}
For which $s$-graphs $H$ do we have \[\lim_{r \to \infty} \pi(H(r)) =0 \ ?\]
\end{ques}

It is well known that for an $s$-graph $H$, $\pi(H)=0$ if and only if $H$ is $s$-partite (see for example~\cite{survey_keevash}), so perhaps there is a similar answer to Question~\ref{q:pi=0}. Indeed, in the note at the end of~\cite{daisies}, Robert Johnson and Noga Alon independently make the attractive observation that for a $2$-graph $H$ we have $\lim_{r \to \infty} \pi(H(r)) =0$ if and only if $H$ is $3$-partite, answering Question~\ref{q:pi=0} in the case $s=2$. The question is open for all $s \geq 3$.

Given the fact that $\lim_{r \to \infty} \pi\left(\daisy{s}{s+1}{r}\right) = 0$ for all $s$ and the answer to Question~\ref{q:pi=0} in the case $s=2$, it would be natural to guess that for an $s$-graph $H$, we have  $\lim_{r \to \infty} \pi(H(r)) =0$ if and only if $H$ is $(s+1)$-partite. However, this is not the correct characterisation, even for $s=3$. Indeed, let $T$ be the $3$-graph obtained from $K_5^3$ by removing two edges intersecting in one vertex. Then $T$ is not $4$-partite, but $\lim_{r \to \infty} \pi(T(r)) = \lim_{r \to \infty} \pi(T^*(r)) =0$, where the first equality holds by Observation~\ref{eq:dual} and the second equality holds because $T^*$ is a $3$-partite $2$-graph.

\bigskip
Note that after completing this paper, the authors learned that Marko Pejic~\cite{pejić2026turanproblemshypercubesdaisies} independently obtained a proof of Theorem~\ref{thm:main}, using the same construction. Pejic also applied this result to Turán densities of hypergraph products, specifically showing that for all $r$-uniform hypergraphs $\mathcal{H}$ that are not $r$-partite, the value of $1 -\pi(\mathcal{H}^d)$ tends to zero  exponentially fast as $d \to \infty$.  

\section*{Funding Acknowledgement and AI Declaration}

The second author is supported by a Kempe Foundation scholarship. The authors did not use AI.

\bibliographystyle{plain}
\bibliography{turan_density}

\end{document}